\documentclass[reqno,12pt]{amsart}

\usepackage{a4}
\usepackage{amssymb,amsmath,amsthm}
\usepackage{hyperref}
\usepackage{enumerate}
\usepackage[all]{xypic}

\usepackage{tikz}
\usetikzlibrary{matrix}
\usetikzlibrary{cd}
\usepackage{todonotes}
\usepackage{color}
\usepackage{comment}

\newtheorem{Theorem}{Theorem}[section]
\newtheorem{Lemma}[Theorem]{Lemma}

\newtheorem{Proposition}[Theorem]{Proposition}

\theoremstyle{definition}
\newtheorem{Definition}[Theorem]{Definition}
\newtheorem{Remark}[Theorem]{Remark}

\newcommand{\be}{\begin{equation}}
\newcommand{\ee}{\end{equation}}
\newcommand{\beq}{\begin{eqnarray}}
\newcommand{\eeq}{\end{eqnarray}}
\newcommand{\beqs}{\begin{eqnarray*}}
\newcommand{\eeqs}{\end{eqnarray*}}

\newcommand\R{\mathbb R}

\newcommand{\supp}{\operatorname{supp}}
\newcommand{\id}{\operatorname{id}}
\newcommand{\ad}{\operatorname{ad}}

\newcommand{\X}{\mathfrak{X}}
\newcommand{\fg}{\mathfrak{g}}

\begin{document}

\title{The Lie algebra of contact vector fields is centrally closed} 

\author[A.~Fotiadis]{Anastasios Fotiadis}

	\address{Anastasios Fotiadis,
	Université Claude Bernard Lyon 1
	Bâtiment Jean Braconnier
	21, avenue Claude Bernard
	69100 VILLEURBANNE}

	\email{fotiadis@math.univ-lyon1.fr}

\author[S.~Haller]{Stefan Haller}

	\address{Stefan Haller,
		Department of Mathematics,
		University of Vienna,
		Oskar-Morgenstern-Platz 1,
		1090 Vienna,
		Austria.
		\href{https://orcid.org/0000-0002-7064-2215}{ORCID 0000-0002-7064-2215}}

	\email{stefan.haller@univie.ac.at}

\author[B.~Janssens]{Bas Janssens}

	\address{Bas Janssens,
		Delft Institute of Applied Mathematics,
		Delft University of Technology,
		Delft, The Netherlands.
		\href{https://orcid.org/0000-0002-2107-6763}{ORCID 0000-0002-2107-6763}}

	\email{b.janssens@tudelft.nl}

\author[C.~Vizman]{Cornelia Vizman}

	\address{Cornelia Vizman,
		Department of Mathematics,
		West University of Timi\c soara,
		Bd. V. Parvan 4,
		300223 Timi\c soara,
		Romania.
		\href{https://orcid.org/0000-0002-5551-3984}{ORCID 0000-0002-5551-3984}}

	\email{cornelia.vizman@e-uvt.ro}

\begin{abstract}
	We show that the second continuous Lie algebra cohomology of the Lie algebra of contact vector fields is trivial. 
\end{abstract}
\maketitle

\section{Introduction}

The Lie algebra $\X(M,\xi)$ of vector fields that preserve the contact structure $\xi$ on a manifold $M$ 
is one of the four classical infinite-dimensional Lie algebras studied by \'{E}.~Cartan~\cite{Cartan1909}, 
the other three being the Lie algebra of all vector fields, the Lie algebra of symplectic vector fields, and the Lie algebra of divergence free vector fields.
In this article we show that $\X(M,\xi)$ is centrally closed, in the sense that its continuous second Lie algebra cohomology with trivial coefficients is zero.

Describing the first Lie algebra cohomology is equivalent to finding the commutator ideal. 
For the classical infinite-dimensional Lie algebras, this was completely resolved in the 1970's 
in a series of papers by Omori \cite{Omori74}, Lichnerowicz \cite{Lichnerowicz1974, ALDM74} and others.

Describing the second Lie algebra cohomology comes down to to classifying central extensions.
This was resolved for the Lie algebra of Hamiltonian vector fields in \cite{VizmanJanssens2015}, 
for the Lie algebras of all divergence free vector fields in \cite{VRJ24} (following a conjecture by Roger \cite{Roger1995}), 
and for the Lie algebra of all vector fields in \cite{Fuks86}, see also \cite{Miaskiwskyi2022} for a modern account and \cite{JanssensNiestijl2025} for the compactly supported case.
In this sense, the current classification of 2-cocycles for the Lie algebra of contact vector fields completes 
the description of second cohomology groups for the classical infinite-dimensional Lie algebras.
 
For the Lie algebra $\X(M)$ of all smooth vector fields on a manifold $M$, the 
full cohomology ring can be described in terms of the topology of the underlying manifold by 
the results of Gelfand, Fuks, Bott and Segal \cite{GF69, GF70a, GF70b, BS77}.  
  
To the best of our knowledge, no such description is currently available for the other 3 classical Lie algebras, 
although much more is known about the corresponding Lie algebras of formal vector fields. 
  
For the Lie algebra $\fg = \R[t, x_1, \ldots, x_n, y_1, \ldots, y_n]$ of formal contact vector fields on $\R^{2n+1}$ 
(considered as polynomials with the Jacobi bracket), Guillemin and Shnider \cite{GuilleminShnider1973} have shown that $H^q(\fg, \R) = 0$ for $q\leq n$.
Feigin \cite{Feigin1982} shows that $H^{\bullet}(\fg, \R)$ is isomorphic to the cohomology ring of the inverse image of the $2(2n+1)$-dimensional skeleton of the base of 
the universal $(\mathrm{Gl}(1,\R) \times \mathrm{Sp}(2n,\R))$-bundle, a result analogous to the Lie algebra of all formal vector fields \cite{GF70b, Fuks86}.

Takamura \cite{Ta08} shows that the relative cohomology of $\fg$ with respect to the subalgebra of formal symplectic vector fields is zero,
and, following Feigin,  that $H^{\bullet}(\fg, \R) = H^{\bullet}_{0}(\fg, \R)$,
the cohomology of the subcomplex of $C^{\bullet}(\fg, \R)$ that is annihilated by a Cartan subalgebra of $\mathfrak{sp}(2n+2,\R) \subseteq \fg$.
From this it follows that $H^q(\fg,\R)$ vanishes for $q\leq 2n$ and $q>2n^2+7n+6$. 
In particular, $H^2(\fg, \R) = 0$ also in dimension $2n+1 = 3$ (the case $n\geq 2$ is already clear from \cite{GuilleminShnider1973}).
 
Ovsienko \cite{Ovsienko1990} constructs central extensions of a semidirect product of the Lie algebra of contact vector fields by certain modules of tensor fields.

 
 

The remaining part of this paper is organized as follows.
In Section~\ref{S:contact} we recall necessary background from contact geometry.
In Section~\ref{S:cohomology} we collect basic facts on the continuous cohomology of locally convex Lie algebras.
In Section~\ref{S:perfect} we generalize Omori's perfectness result to contact vector fields with unrestricted support.
In Section~\ref{S:local} we compute the second Lie algebra cohomology for open subsets in the Heisenberg group, our local contact model.
In Section~\ref{S:localtoglobal} we assemble the pieces and prove the main results, cf.~Theorems~\ref{thm_global_compact} and \ref{thm_global}.

\section{Contact structures}\label{S:contact}

In this section, we recall basic facts from contact geometry that will be used later on.
For more details we refer to \cite{A89,G08,LM87}.

Let $M$ be a manifold with a smooth hyperplane distribution $\xi \subseteq TM$.
The corresponding quotient bundle is a real line bundle over $M$ that will be denoted by $\ell := TM/\xi$.
The natural projection $TM\to\ell$ provides a canonical 1-form with values in $\ell$ we denote by $\theta \in \Omega^1(M,\ell)$, 
\[
	\theta_{x}(v) = [v],\qquad v\in T_xM.
\]
The canonical 2-form $\Omega\in\Gamma(\Lambda^2\xi^*\otimes\ell)$ on $\xi$ is well defined by 
\[
	\Omega_x(v,w) = -\theta_x([v,w]),\qquad v,w\in\xi_x.
\]
The distribution $\xi$ is called a \emph{contact structure} if $\Omega_x$ is nondegenerate at every point $x\in M$ or, equivalently, if $\xi$ is maximally non-integrable.
In particular, if $M$ carries a contact structure, its dimension must be odd.

From here on we assume $\xi$ to be a contact structure on a manifold $M$ of dimension $2n+1$.
A contact vector field is an infinitesimal symmetry of $\xi$, that is, a vector field whose flow preserves the subbundle $\xi$.
We denote the Lie algebra of contact vector fields by
\[
	\X(M,\xi) = \{X\in \X(M):[X,\Gamma(\xi)] \subseteq \Gamma(\xi)\}.
\]
The following well known fact will be used throughout the text:

\begin{Proposition}\label{contactPotentials}
	There is a linear isomorphism $\X(M,\xi) \rightarrow \Gamma(\ell)$ defined by
	\begin{equation}\label{E:vf.ell}
		\X(M,\xi) \rightarrow \Gamma(\ell),\quad X \mapsto \theta(X).
	\end{equation}
	Its inverse,
	\begin{equation}\label{E:vf.ell.inv}
		\Gamma(\ell)\to\mathfrak X(M,\xi),\quad\sigma\mapsto X_\sigma
	\end{equation}
	is given by a differential operator of order one.
	Here $X_\sigma\in\mathfrak X(M,\xi)$ denotes the unique contact vector field with $\theta(X_\sigma)=\sigma$.
	For $f\in C^\infty(M)$ we have
	\begin{equation}\label{E:Xfsigma}
		X_{f\sigma}=fX_\sigma-\sharp(df|_\xi\otimes\sigma)
	\end{equation}
	where $\sharp\colon\xi^*\otimes\ell\to\xi$ denotes the vector bundle isomorphism provided by $\Omega$.
\end{Proposition}
	
	Since this fact is central to our study we recall the proof.
	In the cooriented case this can be found in \cite[Thm~2.3.1]{G08} for instance.

\begin{proof}
	As $\Omega$ is non-degenerate, $\X(M,\xi) \cap \Gamma(\xi) = \{0\}$.
	Hence, the map in \eqref{E:vf.ell} is injective.  
	To show that it is surjective, let $\sigma \in \Gamma(\ell)$ and choose $X\in \X(M)$ with $\theta(X) = \sigma$. 
	The map $L_{X} \colon \Gamma(\xi) \rightarrow \Gamma(\ell)$ defined by $L_{X}(Y) := \theta([X,Y])$ is $C^{\infty}(M)$-linear, 
	and hence defines a smooth section $L_{X} \in\Gamma(\xi^* \otimes \ell)$.
	Since $\Omega \colon \xi\otimes \xi \rightarrow  \ell$ is nondegenerate, it defines a bundle isomorphism
	$\flat \colon \xi \rightarrow \xi^*\otimes \ell$, $(\flat v)(w)=\Omega(v,w)$ with $v,w\in\xi_x$ whose inverse is denoted by $\sharp \colon \xi^*\otimes \ell \rightarrow \xi$.
	The vector field $X_{\sigma} = X + \sharp L_{X}$ then satisfies $\theta(X) = \theta(X_{\sigma})$ because $\sharp L_X$ takes values in $\xi=\ker\theta$. 
	Since for all $Y\in \Gamma(\xi)$
	\[
		\theta([X + \sharp L_X, Y]) = \theta([X,Y]) - \Omega(\sharp L_X, Y) = L_X(Y) - L_X(Y) = 0,
	\]
	it also satisfies $\theta([X_{\sigma}, Y]) = 0$.
	Hence, $X_\sigma\in\mathfrak X(M,\xi)$.
	Moreover, as 
	\[
		L_{fX}(Y)=\theta([fX,Y])=f\theta([X,Y])-Y(f)\theta(X)=fL_X(Y)-(df)(Y)\sigma
	\]
	for all $Y\in\Gamma(\xi)$, we have $L_{fX}=fL_X-df|_\xi\otimes\sigma$, whence \eqref{E:Xfsigma}.
	The latter formula also shows that $\sigma\mapsto X_\sigma$ is a first order differential operator.
\end{proof}

Using the isomorphism in \eqref{E:vf.ell.inv} to transfer the Lie bracket of contact vector fields to sections of $\ell$, 
we obtain a Lie bracket $\{\,\cdot\,,\,\cdot\,\} \colon \Gamma(\ell) \times \Gamma(\ell) \rightarrow \Gamma(\ell)$ such that 
\[
	[X_\sigma,X_\tau]=X_{\{\sigma,\tau\}},\qquad\sigma,\tau\in\Gamma(\ell).
\]
Using \eqref{E:Xfsigma} we obtain $\{\sigma,f\tau\}=\theta([X_\sigma,X_{f\tau}])=\theta([X_\sigma,fX_\tau])=f\theta([X_\sigma,X_\tau])+X_\sigma(f)\theta(X_\tau)=f\{\sigma,\tau\}+X_\sigma(f)\tau$, that is,
\begin{equation}\label{E:adDO}
	\{\sigma,f\tau\}=f\{\sigma,\tau\}+X_\sigma(f)\tau,\qquad\sigma,\tau\in\Gamma(\ell), f\in C^\infty(M).
\end{equation}
Hence, the Lie bracket on $\Gamma(\ell)$ is a first order differential operator in each of the arguments, in other words, it is a Jacobi bracket.

\subsection*{Contact forms}

A contact structure is \emph{co-orientable} if $\ell$ is trivializable. 
A trivialization of $\ell$ is the same thing as a 1-form $\alpha\in\Omega^1(M)$ with $\xi_x = \ker(\alpha_{x})$ for all $x\in M$.
Under this trivialization, we identify $\theta \in \Omega^1(M,\ell)$ with $\alpha \in \Omega^1(M)$ 
and $\Omega\in\Gamma(\Lambda^2\xi^*\otimes\ell)$ with $d\alpha|_{\xi \times \xi}\in\Gamma(\Lambda^2\xi^*)$.
Hence, the kernel of a 1-form $\alpha$ on a manifold of dimension $2n+1$ defines a contact structure if and only if $\alpha\wedge(d\alpha)^n$ is nowhere vanishing, i.e., a volume form.
A vector field $X\in \Gamma(TM)$ preserves the contact structure if and only if $L_{X}\alpha = \lambda \alpha$ for some $\lambda \in C^{\infty}(M)$.
This follows from the formula $(L_X\alpha)(Y)=X(\alpha(Y))-\alpha([X,Y])$ for the Lie derivative.
In particular, the Reeb vector field $R$ characterized by $i_R\alpha=1$ and $i_Rd\alpha=0$ is a contact vector field.

Via the trivialization of $\ell$ provided by $\alpha$, we identify $\Gamma(\ell)$ with $C^\infty(M)$.
The contact vector field corresponding to a function $f\in C^\infty(M)$, cf.~Proposition~\ref{contactPotentials}, is the unique vector field $X_f\in\mathfrak X(M,\xi)$ satisfying:
\begin{align}
	i_{X_{f}} \alpha &= f\label{DefVectorField1}
	\\
	i_{X_{f}} d\alpha &= -df + R(f)\alpha\label{DefVectorField2}.
\end{align}
Indeed, if $X$ is a vector field with $\alpha(X)=f$, then the contact condition $L_{X}\alpha = \lambda \alpha$ is equivalent to
$i_{X} d\alpha = -df + \lambda \alpha$ by the Cartan formula $L_X=i_{X} d + di_{X}$. 
Since $i_{R}d\alpha = 0$ and $i_{R}\alpha = 1$, we find $\lambda = R(f)$, so in particular 
\[
	L_{X_{f}} \alpha = R(f) \alpha.
\]
The Reeb vector field $R$ corresponds to the constant function $f\equiv1$.

Using the identification between $\mathfrak X(M,\xi)$ and $C^\infty(M)$, we transfer the Lie bracket of contact vector fields to a Lie bracket on smooth functions denoted by
$\{\,\cdot\,,\,\cdot\,\}\colon C^\infty(M)\times C^\infty(M)\to C^\infty(M)$.
Hence,
\[
	[X_f,X_g]=X_{\{f,g\}},\qquad f,g\in C^\infty(M).
\]
As $\{f,g\}=\alpha([X_f,X_g])=X_f(\alpha(X_g))-(L_{X_f}\alpha)(X_g)=X_f(g)-R(f)g$, we have
\begin{equation}\label{E:bra.func}
	\{f,g\} = X_{f}(g) - R(f)g.
\end{equation}
So the adjoint action on $C^{\infty}(M)$ is not quite the Lie derivative,
\begin{equation}\label{E:bra.func.2}
	\mathrm{ad}_{f} = L_{X_f} - R(f)\id,
\end{equation}
and the compatibility between the ring structure of $C^{\infty}(M)$ and its Lie algebra structure is expressed by
\[
	\{f,gh\} = \{f,g\}h + g\{f,h\} + R(f)gh.
\]

For the Lie derivative of the volume form $\mu = \alpha \wedge (d\alpha)^n$ along the vector field $X_{f}$ we find
\begin{equation}\label{eq:ContactScalingVolumeScaling}
	L_{X_{f}}\mu =  (n+1)R(f)\mu.
\end{equation}
Indeed, $L_{X_{f}}\alpha = R(f) \alpha$, so $L_{X_{f}}d\alpha = R(f)d\alpha + dR(f)\wedge \alpha$, and the second term vanishes when wedged with $\alpha$.
So $\mathrm{ad}_{f} g = L_{X_f} g - \frac{1}{n+1}\mathrm{div}_{\mu}(X_f)g$.

\subsection*{Local model}

According to Darboux's theorem, every contact manifold of dimension $2n+1$ is locally diffeomorphic to $\mathbb R^{2n+1}$ with the standard contact structure given by the standard contact form $dt+\sum_{i=1}^nx_idy_i$.

We will consider another local model for contact manifolds which is more convenient in our setting, namely the Heisenberg model.
Let $H:=\mathbb{R}^{2n+1}$ denote the \emph{Heisenberg group} with group law 
\[
	(t,x,y)\cdot (t',x',y'):=\left(t+t'+ \sum_{i=1}^n(x_iy'_i-y_ix'_i),x+x',y+y'\right),
\]
where $x=(x_1,\ldots,x_n)$ and $y=(y_1,\ldots,y_n)$.
On $H$ there is a right-invariant contact $1$-form given by 
\begin{equation}\label{eq:skewsymmmetricnormalform}
	\alpha = \frac{1}{2}\Big(dt + \sum_{i=1}^{n} (x_i dy_i - y_i dx_i)\Big).
\end{equation}
By the Darboux Theorem \cite[\S2.5.1]{G08}, given a contact manifold $M$ of dimension $2n+1$ with locally defining contact form $\tilde\alpha$, 
for any point $p\in M$ there exist open neighborhoods $U$ of $p$ and $V$ of $0\in H$, and a diffeomorphism $\phi:V\to U$ such that $\phi(0)=p$ and $\phi^*\tilde\alpha=\alpha$.

In these Heisenberg coordinates, we have 
\[
	d\alpha = \sum_{i=1}^{n} dx_i\wedge dy_i
\]
and the Reeb vector field is 
\begin{equation}\label{E:Reeb}
	R = 2\partial_t.
\end{equation}
Using the characterization in \eqref{DefVectorField1} and \eqref{DefVectorField2}, one readily checks that the contact vector field corresponding to $f\in C^\infty(\mathbb R^{2n+1})$ is given by
\[
	X_{f} = \Big(2f - \sum_{i=1}^{n} (x_if_{x_i} + y_i f_{y_i})\Big)\partial_{t}+
	\sum_{i=1}^{n}\big(x_if_t - f_{y_i}\big)\partial_{x_i} + \big(y_i f_t +f_{x_i}\big)\partial_{y_i}.
\]
Combining this with \eqref{E:bra.func} we obtain a formula for the Jacobi bracket,
\begin{equation}\label{JacobiBracket}
	\begin{aligned}
		\{f,g\} = 2(fg_t - gf_t) &+ \sum_{i=1}^{n} x_i(f_tg_{x_i} - g_t f_{x_i})
		\\&+ \sum_{i=1}^{n} y_i(f_tg_{y_i} - g_t f_{y_i}) + \sum_{i=1}^{n}(f_{x_i}g_{y_i} - g_{x_i} f_{y_i}).
	\end{aligned}
\end{equation}


Using \eqref{E:bra.func.2}, we find
\begin{equation}\label{eq:innergradingelement}
	\ad_t = 2t\partial_t + \sum_{i=1}^{n}(x_i \partial_{x_i} + y_i \partial_{y_i} )- 2\id,
\end{equation}
so in these coordinates $t$ is the \emph{grading element}. 
This will become clear in Section~\ref{S:local}, where we explain how $\ad_t$ provides a grading on the Lie algebra of polynomial functions.
For later use we also record 
\begin{equation}\label{eq:adtsquared}
	\mathrm{ad}_{t^2} = 2t(L_{E} - 2\id)
\end{equation}
where $E = t\partial_t + \sum_{i} (x_i \partial_{x_i} + y_i \partial_{y_i})$ is the Euler vector field on $\R^{2n+1}$.

Let us finally point out that the contact vector fields corresponding to the functions $f=1$, $f=x_i$, and $f=y_i$ are given by
\begin{equation}\label{E:h.vf}
	X_1=R=2\partial_t,\qquad X_{x_i}=x_i\partial_t+\partial_{y_i},\qquad X_{y_i}=y_i\partial_t-\partial_{x_i}.
\end{equation}
They form a left invariant frame for the tangent bundle of the Heisenberg group where $X_1$ is central and $[X_{x_i},Y_{y_j}]=\delta_{ij}X_1$.

\section{Locally convex Lie algebras}\label{S:cohomology}

We present here some standard facts about locally convex Lie algebras and their continuous cohomology. For a more detailed treatment, we refer the reader to \cite{Fuks86},\cite{Nee06}, and for a general introduction to Lie algebra cohomology, to the classic monograph \cite{Kna88}.  

Recall that a locally convex space is a vector space endowed with a locally convex topology, i.e., a topology defined by a family of semi-norms which we assume to be Hausdorff.
A \emph{Fr\'echet space} is a complete locally convex space whose topology can be described by countably many semi-norms.
A countable strict inductive limit of Fr\'echet spaces is called \emph{$LF$-space,} cf.~\cite[Chap~13]{Tre67}.

\begin{Definition}
	A \emph{locally convex Lie algebra} is a locally convex space $\mathfrak g$ equipped with a jointly continuous, skew-symmetric bilinear operation 
	$[-,-]\colon\fg\times\fg\rightarrow\fg$	that satisfies the Jacobi identity
	\[
		[u,[v,w]]+[v,[w,u]]+[w,[u,v]]=0,\qquad u,v,w\in\mathfrak g.
	\]
	A locally convex Lie algebra is called \emph{Fr\'echet Lie algebra} or \emph{$LF$-Lie algebra} if the underlying topological vector space is a Fréchet space or an $LF$-space. 
\end{Definition}

If $E$ is a smooth vector bundle over a smooth (second countable) manifold $M$, then the space of smooth sections, denoted by $\Gamma(E)$, is a Fr\'echet space with the usual topology of uniform convergence of all derivatives on compact subsets.
The space of compactly supported smooth sections, denoted by $\Gamma_c(E)$, is an $LF$-space when equipped with the strict inductive limit topology, $\Gamma_c(E)=\varinjlim_i\Gamma_{K_i}(E)$.
Here $K_1\subseteq K_2\subseteq K_3\subseteq\cdots$ is an exhaustion of $M$ by countably many compact subsets and $\Gamma_K(E)$ denotes 
the Fr\'echet space of smooth sections with support in $K$, equipped with the subspace topology of $\Gamma(E)$, i.e., the topology of uniform convergence of all derivatives.

Standard examples of locally convex Lie algebras are the Fr\'echet Lie algebra of all vector fields, $\mathfrak X(M)=\Gamma(TM)$,
and the $LF$-Lie algebra of compactly supported vector fields, $\mathfrak X_c(M)=\Gamma_c(TM)$, on a manifold $M$ with the topologies recalled in the preceding paragraph.
The continuity of the Lie bracket follows from the fact that it is given by a differential operator.

If $(M,\xi)$ is a contact manifold with associated line bundle $\ell=TM/\xi$, then the locally convex spaces $\Gamma(\ell)$ and $\Gamma_c(\ell)$ are, respectively, Fr\'echet and $LF$-Lie algebras when equipped with the Jacobi bracket. 
The continuity of the bracket follows from the expression in \eqref{E:adDO}.
If we equip $\mathfrak X(M,\xi)$ and $\mathfrak X_c(M,\xi)$ with the subspace topologies inherited from $\mathfrak X(M)$ and $\mathfrak X_c(M)$, respectively,
then the canonical identifications $\mathfrak X(M,\xi)=\Gamma(\ell)$ and $\mathfrak X_c(M,\xi)=\Gamma_c(\ell)$, cf.~Proposition~\ref{contactPotentials}, are isomorphisms of locally convex Lie algebras.
Indeed, the identification in~\eqref{E:vf.ell} and its inverse are given by differential operators of order zero and one, respectively.

\subsection*{Continuous Lie algebra cohomology}

Let $\fg$ be a locally convex Lie algebra, and suppose $V$ is a locally convex $\fg$-module, i.e., $V$ is a locally convex space equipped with a jointly continuous action $\mathfrak g\times V\to V$. 
Let $C^n(\fg,V)$ denote the space of jointly continuous, skew-symmetric $n$-linear maps on $\fg$ with values in $V$. 
These spaces form a complex $C^\bullet(\fg,V)$ when equipped with the Chevalley--Eilenberg differential $d\colon C^n(\fg,V)\to C^{n+1}(\fg,V)$ given by the formula
\begin{equation*}
	\begin{aligned}
		d\omega(v_0,\ldots,v_n)=\sum_{0\leq i<j\leq n}(-1)^{i+j}&\omega([v_i,v_j],v_0,\ldots,\widehat{v_i},\ldots,\widehat{v_j},\ldots v_n)
		\\+&\sum_{0\leq i\leq n}(-1)^{i}v_i\cdot\omega(v_0,\ldots,\widehat{v_i},\ldots,v_n),
	\end{aligned}
\end{equation*}
where $v_0,\dotsc,v_n\in\mathfrak g$.
As usual, the hat indicates the omission of the corresponding argument. 
For a trivial $\fg$-module $V$ the differential simplifies to 
\[
	d\omega(v_0,\ldots,v_n)=\sum_{0\leq i<j\leq n}(-1)^{i+j}\omega([v_i,v_j],v_0,\ldots,\widehat{v_i},\ldots,\widehat{v_j},\ldots v_n).
\]

\begin{Definition}
	The continuous Lie algebra cohomology of $\fg$ with coefficients in $V$ is the cohomology $H^n(\fg,V)$ of the complex $(C^\bullet(\fg,V),d)$. That is 
	\[
		H^n(\fg,V):=\frac{Z^n(\fg,V)}{B^n(\fg,V)},
	\]
	where $Z^n(\fg,V)=\{\omega\in C^n(\fg,V)\vert d\omega=0\}$ denotes the space of \emph{$n$-cocycles} and $B^n(\fg,V)=dC^{n-1}(\mathfrak g,V)$ the space of \emph{$n$-coboundaries}.
\end{Definition}
\begin{Remark}
	Throughout, we distinguish between algebraic and continuous
	Lie algebra cohomology. For a locally convex Lie algebra $\fg$
	and an algebraic $\fg$-module $V$, we denote by
	$C^\bullet_{\mathrm{alg}}(\fg,V)$ the complex of alternating
	multilinear maps with values in $V$, without imposing any
	continuity conditions, and by $H^\bullet_{\mathrm{alg}}(\fg,V)$
	its cohomology \cite{Kna88}. If $V$ is a locally convex
	$\fg$-module, we denote by $C^\bullet(\fg,V)$ the subcomplex
	of continuous cochains and by $H^\bullet(\fg,V)$ its cohomology.
\end{Remark}

For the trivial $\fg$-module $V=\mathbb R$ we clearly have $H^0(\fg,\mathbb{R})=\mathbb{R}$. 
In degree $1$, the cohomology is given by the topological dual, $H^1(\fg,\mathbb{R})=(\fg/\overline{[\fg,\fg]})'$, where $\overline{[\fg,\fg]}$ is the closure of the commutator ideal $[\fg,\fg]$. 
Hence, the vanishing of $H^1(\fg,\mathbb{R})$ is equivalent to $\fg=\overline{[\fg,\fg]}$. Similarly, the vanishing of $H^1_{alg}(\fg,V)$ is equivalent to $\fg=[\fg,\fg]$.
\begin{Definition}
	A Lie algebra $\fg$ is called \emph{(algebraically) perfect} if $\fg=[\fg,\fg]$.
\end{Definition}


The second cohomology $H^2(\fg,\mathbb{R})$ classifies \textit{continuous central extensions} of $\fg$ by $\mathbb{R}$.
Let us recall this basic fact in more details.

\begin{Definition}
	A \textit{continuous central extension} of $\fg$ by $\mathbb{R}$ is a short exact sequence of locally convex Lie algebras
	\begin{equation}\label{E:ext}
		0\longrightarrow\mathbb{R}\overset{\iota}\longrightarrow\widehat{\fg}\overset{\pi}{\longrightarrow}\fg\longrightarrow 0,
	\end{equation}
	where $\pi$ is a continuous Lie algebra morphism with central kernel $\mathbb R$.
	We, moreover, assume that $\pi$ admits a continuous linear right inverse (split) which, however, is not required to be a Lie algebra homomorphism.
	This extension is said to be isomorphic to another continuous central extension $0\to\mathbb R\xrightarrow{\iota'}\widehat{\mathfrak g}'\xrightarrow{\pi'}\mathfrak g\to0$
	if there exists an isomorphism of locally convex Lie algebras $\widehat{\mathfrak g}\cong\widehat{\mathfrak g}'$ intertwining $\iota$ with $\iota'$ and $\pi$ with $\pi'$.
\end{Definition}

The trivial extension $\mathbb R\oplus\mathfrak g$, i.e., the direct sum of $\mathfrak g$ and the abelian Lie algebra $\mathbb R$ is the simplest example of a continuous central extension.
Here $\iota(x)=(x,0)$, $\pi(x,u)=u$, and $[(x,u),(y,v)]=(0,[u,v])$ where $x,y\in\mathbb R$ and $u,v\in\mathfrak g$.

More generally, every continuous $2$-cocycle $\omega\in Z^2(\mathfrak g;\mathbb R)$ provides a continuous central extension $\mathbb R\oplus_\omega\mathfrak g$ with underlying topological vector space $\mathbb R\oplus\mathfrak g$, 
maps $\iota(x)=(x,0)$, $\pi(x,u)=u$, and Lie bracket given by 
\[
	[(x,u),(y,v)]:=(\omega(u,v),[u,v]),\qquad x,y\in\mathbb R,u,v\in\mathfrak g.
\]
Note that cohomologous cocycles give rise to isomorphic Lie algebra extensions.
Indeed, if $\omega'=\omega-d\alpha$ with $\alpha\colon\mathfrak g\to\mathbb R$ continuous, then the map $\mathbb R\oplus_\omega\mathfrak g\to\mathbb R\oplus_{\omega'}\mathfrak g$, $(x,u)\mapsto(x+\alpha(u),u)$ 
is an isomorphism of locally convex Lie algebras which is compatible with the inclusion $\iota$ and the projection $\pi$. 

\begin{Proposition}
	Continuous central extensions of $\fg$ by $\mathbb{R}$ are classified (up to isomorphism) by the continuous second Lie algebra cohomology $H^2(\fg,\mathbb{R})$.
\end{Proposition}

\begin{proof}
	We provide here a brief sketch of the proof and we refer to \cite[Proposition 2.9]{VizmanJanssens2015} for the details.
	
	We have already seen that any continuous $2$-cocycle gives rise to a continuous central extension while cohomologous cocycles yield isomorphic extensions. 

	Conversely, if $\sigma\colon\mathfrak g\to\widehat{\mathfrak g}$ is a continuous linear split for a central extension as in \eqref{E:ext}, then 
	the failure of $\sigma$ to be a Lie algebra morphism defines a continuous $2$-cocycle $\omega\in Z^2(\mathfrak g,\mathbb R)$ via
	\[
		\iota(\omega(u,v))=[\sigma(u),\sigma(v)]-\sigma([u,v]),\qquad u,v\in\mathfrak g.
	\]
	A different choice of splitting results in a cohomologous cocycle.
	Indeed, if $\sigma'(u)=\sigma(u)+\iota(\alpha(u))$ with $\alpha\colon\mathfrak g\to\mathbb R$ continuous, then $\omega'=\omega-d\alpha$ where $\iota(\omega'(u,v))=\sigma'([u,v])-[\sigma'(u),\sigma'(v)]$.

	One readily checks that these two constructions are inverse to one another.	
\end{proof}

\section{Perfectness}\label{S:perfect}

Throughout this section $(M,\xi)$ denotes a contact manifold with corresponding line bundle $\ell=\ell_M=TM/\xi$.
Here we will show that the Lie algebras $\mathfrak X_c(M,\xi)=\Gamma_c(\ell)$ and $\mathfrak X(M,\xi)=\Gamma(\ell)$ are (algebraically) perfect. 
This result is due to Omori \cite[Proposition 2, p.~125]{Omori74} in the compactly supported case.
We will extend it to contact vector fields with unrestricted supports using a carefully chosen partition of unity as in \cite{VRJ24}.
Omori's result will permit us to conclude that (algebraic) 2-cocyles $\Gamma_c(\ell)\times\Gamma_c(\ell)\to\mathbb R$ must be diagonal.

We start by recalling Omori's local result.

\begin{Lemma}[\cite{Omori74}]\label{LocalPerfect}
	Let $U$ be an open subset of $\mathbb{R}^{2n+1}$ equipped with the standard contact structure $\xi=\ker(\alpha)$ given by the form $\alpha$ as in \eqref{eq:skewsymmmetricnormalform}. 
	Then $\mathfrak X_c(U,\xi)$ is perfect.
	More precisely, any contact vector field in $\mathfrak X_c(U,\xi)$ can be written as a sum of $2n+2$ commutators of contact vector fields of the same type.
\end{Lemma}

\begin{proof}
	Using the contact form $\alpha$, we identify $\mathfrak X_c(U,\xi)=C^\infty_c(U)$.
	With the help of the formulas recalled in Section~\ref{S:contact}, one readily checks that every smooth function $f$ on $U$ can be written in the form
	\begin{equation}\label{OmorisFormula}
		{(2n+4)}f=\sum_{i=1}^n\bigl(\{x_if,y_i\}-\{y_if,x_i\}\bigr)+\{f,t\}-\{tf,1\}.
	\end{equation}
	This differs slightly from Omori's formula \cite[p.~130]{Omori74} due to the different contact form we use.  
	If $f\in C^\infty_c(U)$, then there exists $\chi\in C^\infty_c(U)$ such that $\chi\vert_{\supp(f)}=1$.
	It is then straightforward to show 
	\[
		(2n+4)f=\sum_{i=1}^n\bigl(\{x_if,\chi y_i\}-\{y_if,\chi x_i\}\bigr)+\{f,\chi t\}-\{tf,\chi\},
	\]
	which is a sum of $2n+2$ commutators in $C^\infty_c(U)$.
\end{proof}

We proceed to the global version:

\begin{Theorem}\label{T:perfect}
	The Lie algebras $\mathfrak X(M,\xi)$ and $\mathfrak X_c(M,\xi)$ are perfect.
\end{Theorem}

\begin{proof} 
	We start with $\mathfrak X_c(M,\xi)=\Gamma_c(\ell)$. 
	By Darboux's theorem, there exists an open cover $\mathcal U=\{U_i:i\in I\}$ of $M$ where each covering set $U_i$ 
	is contactomorphic to an open subset in the local model $\mathbb R^{2n+1}$ with the standard contact form in \eqref{eq:skewsymmmetricnormalform}.
	We may, moreover, assume that each $U_i$ is relatively compact in $M$.
	Let $\{\rho_i:i\in I\}$ be a partition of unity subordinate to $\mathcal U$.
	Hence, the support of $\rho_i$ is compact in $U_i$.
	Let $\sigma\in\Gamma_c(\ell)$. 
	Then $\rho_i\sigma\in\Gamma_c(\ell_{U_i})$ and $\sigma=\sum_{i\in I_\sigma}\rho_i\sigma$ for a finite subset $I_\sigma$ of $I$.
	By Lemma~\ref{LocalPerfect}, there exist $F_i^r,G_i^r\in\Gamma_c(\ell_{U_i})$ such that 
	\[
		\rho_i\sigma=\sum_{r=1}^{2n+2}\{F_i^r,G_i^r\}.
	\]
	We obtain
	\[
		\sigma=\sum_{i\in I_\sigma}\sum_{r=1}^{2n+2}\{F_i^r,G_i^r\}.
	\] 
	Hence, $\mathfrak X_c(M,\xi)$ is perfect. 

	To show perfectness of $\mathfrak X(M,\xi)=\Gamma(\ell)$ we will use a refined argument to deal with infinite sums. 
	By Ostrand's theorem \cite{Ostrand71}, there exist open sets $V_{j,k}$ in $M$, $j\in\{0,\ldots,2n+1\}$, $k\in K_j$ with the following properties:
	\begin{itemize}
		\item Each $V_{j,k}$ is contained in some element of $\mathcal{U}$,
		\item $V_{j,k}\cap V_{j,k'}=\emptyset$ if $k\neq k'$, and
		\item $V_{j,k}$ cover $M$.
	\end{itemize}
	Let $\{\rho_{j,k}\}$ be a partition of unity subordinated to $\{V_{j,k}\}$.
	Hence, the support of $\rho_{j,k}$ is compact in $V_{j,k}$.
	Let $\sigma\in\Gamma(\ell)$.
	Then $\rho_{j,k}\sigma\in\Gamma_c(\ell_{V_{j,k}})$ and 
	\[
		\sigma=\sum_{j=0}^{2n+1}\sum_{k\in K_j}\rho_{j,k}\sigma.
	\]
	By Lemma~\ref{LocalPerfect}, there exist $F_{j,k}^r,G_{j,k}^r\in\Gamma_c(\ell|_{V_{j,k}})$ such that 
	\[
		\rho_{j,k}\sigma=\sum_{r=1}^{2n+2}\{F_{j,k}^r,G^r_{j,k}\}.
	\]
	Therefore,
	\begin{equation}
		\sigma
		=\sum_{j=0}^{2n+1}\sum_{k\in K_j}\sum_{r=1}^{2n+2}\{F^r_{j,k},G^r_{j,k}\}
		=\sum_{j=0}^{2n+1}\sum_{r=1}^{2n+2}\sum_{k\in K_j}\{F^r_{j,k},G^r_{j,k}\}.
	\end{equation}
	If $k\neq k'$, then $V_{j,k}\cap V_{j,k'}=\emptyset$ and $\{F^r_{j,k},G^r_{j,k'}\}=0$ by the locality of the Jacobi bracket.
	We obtain,
	\[
		\sigma
		=\sum_{j=0}^{2n+1}\sum_{r=1}^{2n+2}\Bigl\{\sum_{k\in K_j}F^r_{j,k},\sum_{k\in K_j}G^r_{j,k}\Bigr\}
		=\sum_{j=0}^{2n+1}\sum_{r=1}^{2n+2}\{f^r_j,g^r_j\},
	\]
	with $f^r_j=\sum_{k\in K_j}F^r_{j,k}$ and $g_j^r=\sum_{k\in K_j}G^r_{j,k}$.
	Hence, $\mathfrak X(M,\xi)$ is perfect.
\end{proof}

\subsection*{Diagonal 2-cocycles}

Diagonal cochains where introduced in \cite{Fuks86}, for the purpose of defining the \emph{diagonal cohomology} of the Lie algebra of vector fields, 
an important tool in the computation of continuous cohomology for Lie algebras of formal vector fields.
For details we refer to the monograph \cite{Fuks86} and \cite{Miaskiwskyi2022}. 

They were also later appeared in \cite{VizmanJanssens2015}, \cite{VRJ24} and \cite{JanssensNiestijl2025} for the computation of continuous cohomology on various algebras of vector fields. 
The main idea behind this is that perfectness of the Lie algebra will immediately imply that all $2$-cocycles are diagonal. This is the subject of the following proposition.

\begin{Definition}
	A $2$-cochain $\psi\colon\Gamma_c(\ell)\times\Gamma_c(\ell)\to\mathbb{R}$ is called \textit{diagonal} if 
	$\psi(\sigma,\tau)=0$ whenever $\mathrm{supp}(\sigma)\cap\mathrm{supp}(\tau)=\emptyset$.
\end{Definition}

\begin{Proposition}\label{diagonal}
	Every (algebraic) 2-cocycle $\psi \colon \Gamma_{c}(\ell) \times \Gamma_{c}(\ell) \rightarrow \R$ is diagonal.
\end{Proposition}

\begin{proof}
	Suppose $\sigma,\tau\in\Gamma_c(\ell)$ have disjoint support.
	Let $U\subseteq M$ be an open set that separates the supports of $\sigma$ and $\tau$, namely $\supp(\tau)\subseteq U$ and $U\cap\supp(\sigma)=\emptyset$.
	Since $\Gamma_{c}(\ell_U)$ is perfect, we can write $\tau$ as a finite sum of commutators $\tau = \sum_{i=1}^{k} \{\tau'_{i}, \tau''_{i}\}$ 
	with $\tau_i',\tau_i''\in\Gamma_c(\ell_U)$.
	Using the cocycle identity, we find 
	\[
		\psi(\sigma, \tau) = - \psi(\tau'_{i}, \{\tau''_{i}, \sigma\}) - \psi(\tau''_{i}, \{\sigma, \tau'_{i}\}).
	\]
	The right hand side is zero because the Lie bracket between sections of disjoint support is zero.
\end{proof}

\subsection*{Extension of 2-cocycles}

We let $\Gamma_c(\ell)'$ denote the continuous dual of $\Gamma_c(\ell)$ equipped with the strong dual topology, i.e., the topology of uniform convergence on bounded subsets.
If $\psi\colon\Gamma_c(\ell)\times\Gamma_c(\ell)\to\mathbb R$ is a jointly continuous bilinear map, then the corresponding linear map
$\widehat\psi\colon\Gamma_c(\ell)\to\Gamma_c(\ell)'$, $\widehat\psi(\sigma)(\tau)=\psi(\sigma,\tau)$ is continuous.
This follows immediately from the definition of the topologies.
\footnote{To wit, $\psi$ is jointly continuous iff there exist seminorms $p$ and $q$ on $\Gamma_c(\ell)$ such that $|\psi(\sigma,\tau)|\leq p(\sigma)q(\tau)$ for all $\sigma,\tau\in\Gamma_c(\ell)$.
The strong dual topology on $\Gamma_c(\ell)'$ is generated by the seminorms $p_B(\phi)=\sup_{\tau\in B}|\phi(\tau)|$ where $B$ runs through the bounded subsets of $\Gamma_c(\ell)$.
Hence, $\widehat\psi$ is continuous iff for every bounded subset $B$ in $\Gamma_c(\ell)$ there exists a seminorm $p$ such that $p_B(\widehat\psi(\sigma))\leq p(\sigma)$, 
equivalently, $|\psi(\sigma,\tau)|\leq p(\sigma)$ for all $\sigma\in\Gamma_c(\ell)$ and all $\tau\in B$.
Clearly, joint continuity of $\psi$ is sufficient for this to hold.
}
If $\psi$ is a cocycle, then $\widehat\psi$ is a cocycle for the coadjoint action of $\Gamma_c(\ell)$ on $\Gamma_c(\ell)'$,
\begin{equation}\label{E:ad*}
	(\ad^*_\sigma\phi)(\tau):=-\phi(\{\sigma,\tau\}),\quad\sigma\in\Gamma_c(\ell),\phi\in\Gamma_c(\ell)',\tau\in\Gamma_c(\ell).
\end{equation}
Indeed, for $\psi\in C^2(\Gamma_c(\ell);\mathbb R)$ and $\sigma,\tau,\rho\in\Gamma_c(\ell)$ we have:
\begin{align*}
	(d\widehat\psi)(\sigma,\tau)(\rho)
	&=(\ad^*_\sigma\widehat\psi(\tau))(\rho)-(\ad^*_\tau\widehat\psi(\sigma))(\rho)-\widehat\psi(\{\sigma,\tau\})(\rho),
	\\&=-\widehat\psi(\tau)(\{\sigma,\rho\})+\widehat\psi(\sigma)(\{\tau,\rho\})-\widehat\psi(\{\sigma,\tau\})(\rho)
	\\&=-\psi(\tau,\{\sigma,\rho\})+\psi(\sigma,\{\tau,\rho\})-\psi(\{\sigma,\tau\},\rho)
	\\&=-(d\psi)(\tau,\sigma,\rho)
\end{align*}

We note that the coadjoint action $\Gamma_c(\ell)\times\Gamma_c(\ell)'\to\Gamma_c(\ell)'$ is \emph{not jointly continuous,} not even for closed manifolds $M$.
Hence, the coadjoint action does not turn $\Gamma_c(\ell)'$ into a $\Gamma_c(\ell)$-module in the sense of Section~\ref{S:cohomology}. It is, however, a module in the algebraic sense,
so that $H^\bullet_{\mathrm{alg}}(\Gamma_c(\ell),\Gamma_c(\ell)')$ is defined.  

\begin{Lemma}\label{L:inj}
	If $\psi\in C^2(\Gamma_c(\ell);\mathbb R)$ is a continuous 2-cocycle such that $\widehat\psi$ is exact, then $\psi$ is exact, 
	i.e., there exists $\beta\in C^1(\Gamma_c(\ell);\mathbb R)=\Gamma_c(\ell)'$ such that $\psi=d\beta$.
\end{Lemma}

\begin{proof}
	If $\widehat\psi$ is exact, then there exists $\beta\in\Gamma_c(\ell)'$ such that $\widehat\psi=d\beta$.
	We obtain
	\[
		\psi(\sigma,\tau)=\widehat\psi(\sigma)(\tau)=(d\beta)(\sigma)(\tau)=(\ad_\sigma^*\beta)(\tau)=-\beta(\{\sigma,\tau\})=(d\beta)(\sigma,\tau)
	\]
	for all $\sigma,\tau\in\Gamma_c(\ell)$, whence $\psi=d\beta$.
\end{proof}

The coadjoint action in \eqref{E:ad*} extends to an action $\Gamma(\ell)\times\Gamma_c(\ell)'\to\Gamma_c(\ell)'$ given by the same formula,
\[
	(\ad^*_\sigma\phi)(\tau)=-\phi(\{\sigma,\tau\}),\quad\sigma\in\Gamma(\ell),\phi\in\Gamma_c(\ell)',\tau\in\Gamma_c(\ell).
\]
This action is \emph{not jointly continuous} either.

\begin{Lemma}\label{L:ext}
	If $\psi\in C^2(\Gamma_c(\ell);\mathbb R)$ is a 2-cocycle, then $\widehat\psi\colon\Gamma_c(\ell)\to\Gamma_c(\ell)'$ 
	extends to a continuous 1-cocycle $\widehat\psi\colon\Gamma(\ell)\to\Gamma_c(\ell)'$.
\end{Lemma}

\begin{proof}
	According to the Schwartz Kernel Theorem, cf.~\cite[Thm~51.7]{Tre67} or \cite[Thm~5.2.1]{Hoe90}, 
	continuous linear operators $C^\infty_c(M)\to C^\infty_c(M)'$ can be identified with distributions on $M\times M$.
	For sections of the line bundle $\ell$ the analogous identification reads
	\[
		L\bigl(\Gamma_c(\ell),\Gamma_c(\ell)'\bigr)
		=\Gamma_c(\ell\boxtimes\ell)'
		=\Gamma^{-\infty}\bigl((\ell\boxtimes\ell)^*\otimes|\Lambda|_{M\times M}\bigr),
	\]
	where $\Gamma^{-\infty}$ denotes distributional sections.
	In view of Proposition~\ref{diagonal}, the distribution corresponding to $\widehat\psi\colon\Gamma_c(\ell)\to\Gamma_c(\ell)'$ is supported along the diagonal in $M\times M$.
	\footnote{In particular, $\hat\psi$ is a differential operator of locally finite order with distributional coefficients, cf.~\cite[Thm~5.2.3]{Hoe90}.}
	Hence, $\widehat\psi$ extends to a continuous operator $\widehat\psi\colon\Gamma(\ell)\to\Gamma_c(\ell)'$.
	As $\Gamma_c(\ell)$ is dense in $\Gamma(\ell)$, this extension also is a 1-cocycle.
\end{proof}

\section{Second cohomology of the local model}\label{S:local}

In this section we will prove the following local result:

\begin{Proposition}\label{thm_local}
	Let $U$ be an open subset in $\mathbb R^{2n+1}$ equipped with the standard contact structure $\xi=\ker(\alpha)$ provided by the contact form in \eqref{eq:skewsymmmetricnormalform}.
	Assume $U$ is connected and has vanishing first de~Rham cohomology, that is, $H^1(U;\mathbb R)=0$.
	Then the $LF$-Lie algebra $\mathfrak X_c(U,\xi)$ of compactly supported contact vector fields on $U$ is centrally closed, i.e.,
	\[
		 H^2\bigl(\mathfrak X_c(U,\xi);\mathbb R\bigr)=0.
	\]
\end{Proposition}

Let $U$ be an open subset of $\mathbb R^{2n+1}$.
We use the contact form $\alpha$ to identify $\mathfrak X(U,\xi)=\Gamma(\ell)=C^\infty(U)$ and $\mathfrak X_c(U,\xi)=\Gamma_c(\ell)=C^\infty_c(U)$.
Via this identification, the Lie bracket of contact vector fields is given by the Jacobi bracket in \eqref{JacobiBracket}, 
turning $C^\infty(U)$ and $C^\infty_c(U)$ into locally convex Lie algebras, a Fr\'echet-Lie algebra and an $LF$-Lie algebra, respectively.
Recall from the preceding section that the coadjoint action of $C^{\infty}(U)$ on $C_{c}^{\infty}(U)'$ is given by
\begin{equation}\label{E:coad}
	(\ad^*_{f}\phi)(g) = -\phi(\{f,g\}),\qquad f\in C^{\infty}(U), \phi\in C^\infty_c(U)', g\in C_{c}^{\infty}(U).
\end{equation} 

To prove Proposition~\ref{thm_local} it suffices, by Lemma~\ref{L:inj} and Lemma~\ref{L:ext}, to show:

\begin{Lemma}\label{L:LocalVan}
	In the situation of Proposition~\ref{thm_local} above, every continuous 1-cocycle $\widehat\psi\colon C^\infty(U)\to C^\infty_c(U)'$ is exact, i.e., 
	there exists $\beta\in C^\infty_c(U)'$ such that $\widehat{\psi}=d\beta$.
\end{Lemma}

In the remaining part of this section we will prove this lemma, following the approach in \cite{VRJ24} and \cite{JanssensNiestijl2025}.

\subsection*{The graded Lie algebra of polynomial contact vector fields}

Let $\fg$ be the subalgebra of $C^{\infty}(U)$ that consists of polynomial functions. 
This algebra is dense in $C^{\infty}(U)$ with respect to the Fr\'echet topology of uniform convergence of all derivatives on compact subsets. 
Hence, it suffices to show:

\begin{Lemma}\label{L:LocalVan.g}
	In the situation of Proposition~\ref{thm_local} above, every (algebraic) 1-cocycle $\mathfrak g\to C^\infty_c(U)'$ is exact.
\end{Lemma}

Let $\fg_n$ be the eigenspace for $\mathrm{ad}_t$ with eigenvalue $n$.
Since $\mathrm{ad}_t$ is a derivation,
\[
	\fg = \bigoplus_{n=-2}^{\infty} \fg_{n}
\]
is a graded Lie algebra, where the degree is given by 
\begin{equation}\label{E:degree}
	\mathrm{deg}(t^a\Pi_{i=1}^{n} x_i^{b_i} \Pi_{i=1}^{n}y_{i}^{c_i}) = 2a + \sum_{i=1}^{n} (b_i + c_i) - 2.
\end{equation}
If $p,q\in\mathfrak g$ are two polynomials in $x_i$ and $y_i$, i.e., independent of $t$, then their Jacobi bracket is given by the Poisson bracket,
\begin{equation}\label{pois}
	\{p,q\} = \sum_{i=1}^np_{x_i}q_{y_i}-q_{x_i}p_{y_i},
\end{equation}
see \eqref{JacobiBracket}.
Thus we recognize the following Lie algebras: 
\begin{itemize}
	\item	The Lie algebra $\mathfrak{h}:=\fg_{\leq -1} = \fg_{-2} \oplus \fg_{-1}$ is the Heisenberg Lie algebra: 
		the center $\fg_{-2}$ is generated by $1$, and $\fg_{-1}$ spanned by $x_i$ and $y_i$ for $1\le i\le n$. 
		Indeed, we have $\{x_i,y_j\} = \delta_{ij} 1$.
		The corresponding contact vector fields are the left invariant vector fields on the Heisenberg group, cf.~\eqref{E:h.vf}.
	\item	The Lie algebra $\fg_0$ is isomorphic to $\mathfrak{sp}(2n,\R) \oplus \R$, with the center $\R$ generated by $t$. 
		Indeed, via the adjoint representation $\mathfrak g_0$ is the Lie algebra of graded derivations of the Heisenberg algebra $\mathfrak h$, 
		hence the Lie algebra of the conformal linear symplectic group.
		More explicitly, one can view the symplectic Lie algebra $\mathfrak{sp}(2n,\R)$ as the Lie algebra of linear symplectic vector fields on $\R^{2n}$,
		identified with quadratic Hamiltonian functions subject to the Poisson bracket \eqref{pois}.
		In particular it is spanned by $x_ix_j$ and $y_i y_j$ for $1\le i\le j\le n$, and $x_iy_j$ for $1\le i,j\le n$ (see \cite{RN} for an explicit description).
	\item	The action of $\mathfrak{sp}(2n,\R)$ on $\fg_{-1} \simeq \R^{2n}$ is the defining representation of the symplectic Lie algebra. 
		The action of $\mathfrak{sp}(2n,\R)$ on $\fg_{-2}\simeq \R$ is trivial.
\end{itemize}

\subsection*{Local vanishing of cohomology}

We will now prove Lemma~\ref{L:LocalVan.g} by induction on the homogeneous degree in $\mathfrak g$.
We begin with a general observation regarding the negative degree part $\mathfrak h=\mathfrak g_{\leq-1}$ of $\mathfrak{g}$.

\begin{Lemma}\label{L:dR}
	We have $H^q(\mathfrak h;C_c^\infty(U)')=H^q(U;\mathbb R)$, for every open subset $U$ in $\mathbb R^{2n+1}$ and all $q$.
\end{Lemma}

\begin{proof}
	Recall that, by definition, $C_c^\infty(U)'=\Gamma^{-\infty}(|\Lambda|_U)$ where the right hand side denotes the distributional sections of the density bundle $|\Lambda|_U$.
	The coadjoint action of $f\in\mathfrak h$ on $C_c^\infty(U)'$ corresponds to the action of the corresponding contact vector field $X_f\in\mathfrak X(U,\xi)$ on densities via the Lie derivative.
	This follows from \eqref{E:coad}, \eqref{E:bra.func}, and the fact that $R(f)=0$ for all $f\in\mathfrak h$.
	\footnote{Geometrically speaking, the latter is due to the fact that $\alpha$ may be considered as a right invariant contact form on the Heisenberg group, for we have $R(f)=(L_{X_f}\alpha)(R)$.
	Algebraically, this follows from \eqref{E:degree} and \eqref{E:Reeb}.}
	Recall that the contact vector fields $X_f$ for $f\in\mathfrak h$ are precisely the left invariant vector fields on the Heisenberg group.
	Hence, $U\times\mathfrak h\to TU$, $(x,f)\mapsto X_f(x)$ provides a trivialization of the tangent bundle.
	We thus obtain a linear isomorphism
	\begin{align}\notag\label{E:Xi}
		\Xi\colon\Omega^q(U)&\to C^q\bigl(\mathfrak h;\Gamma^\infty(|\Lambda|_U)\bigr)
		\\
		\Xi(\beta)(f_1,\dotsc,f_q)&=\beta(X_{f_1},\dotsc,X_{f_q})\cdot\mu
	\end{align}
	where $\beta\in\Omega^q(U)$ and $f_1,\dotsc,f_q\in\mathfrak h$.
	Here $\mu\in\Gamma^\infty(|\Lambda|_U)$ denotes the nowhere vanishing density provided by the contact form, $\mu=|\alpha\wedge(d\alpha)^n|$.
	The map $\Xi$ intertwines the de~Rham differential and the Chevalley-Eilenberg differential with respect to the $\mathfrak h$ action on densities mentioned before.
	Indeed, $L_{X_f}\mu=0$ for $f\in\mathfrak h$ and $[X_g,X_h]=X_{\{g,h\}}$.

	Let $\Gamma^{-\infty}(\Lambda^qT^*U)=\Gamma_c(\Lambda^qTU\otimes|\Lambda|_U)'$ denote the space of distributional $q$-forms on $U$.
	Recall that these can be contracted with smooth vector fields.
	Hence, $\Xi$ extends to an isomorphism of complexes, 
	\[
		\Xi\colon\Gamma^{-\infty}(\Lambda^qT^*U)\to C^q\bigl(\mathfrak h;\Gamma^{-\infty}(|\Lambda|_U)\bigr),
	\]
	given by the same formula as in \eqref{E:Xi}, now for $\beta\in\Gamma^{-\infty}(\Lambda^qT^*U)$.
	The lemma thus follows from de~Rham's theorem \cite{GdR84}.
\end{proof}

\begin{Lemma}\label{Lemma:vanishHeis}
	If $H^1(U;\mathbb R)=0$, then every 1-cocycle $\widehat\psi\colon \fg \rightarrow C^{\infty}_{c}(U)'$ is cohomologous to a 1-cocycle that vanishes on $\fg_{\leq -1}$.
\end{Lemma}

\begin{proof}
	By Lemma~\ref{L:dR}, there exists $T\in C^\infty_c(U)'$, such that after restricting $\widehat{\psi}$ to $\mathfrak g_{\leq-1}$,
	\[
		\widehat{\psi}|_{\fg_{\leq -1}}=dT.
	\]
	Now $\widehat{\psi}$ is cohomologous to $\widehat{\psi}':=\widehat{\psi}-dT$ that clearly vanishes on $\mathfrak g_{\leq-1}$.
\end{proof}

Let $\chi \in C^{\infty}_c(U)'$ denote the constant distribution, $\chi(f) = \int_{U}f \mu$.
By formulas \eqref{E:bra.func.2}, \eqref{eq:ContactScalingVolumeScaling}, and integration by parts, one finds that
\[
	\mathrm{ad}^*_{f}\chi = (n+2)R(f)\cdot \chi.
\]
In particular, this shows that $\R\chi$ is a 1-dimensional representation of $\fg_{\leq 0}$ where
$\fg_{\leq -1}$ and $\mathfrak{sp}(2n,\R) \subseteq \fg_0$ act trivially, and the Euler element $t \in \fg_0$ 
acts by 
\begin{equation}\label{E:chi.action}
	\mathrm{ad}^*_{t} \chi = 2(n+2) \chi.
\end{equation}

\begin{Lemma}\label{Lemma:ConstantValues}
	Assume $U$ to be connected.
	If a 1-cocycle $\widehat{\psi}\colon\mathfrak g\to C^\infty_c(U)'$ vanishes on $\fg_{<n}$ for some nonnegative integer $n$, then $\widehat{\psi}|_{\fg_n}$ takes values in $\R\chi$.
\end{Lemma}

\begin{proof}
	For all $f\in \fg_{\leq -1}$ and $g\in \fg_{n}$, we have 
	\[
		0 = (d\widehat\psi)(f,g)
		  = \mathrm{ad}^*_{f}\widehat{\psi}(g) - \mathrm{ad}^*_{g}\widehat{\psi}(f) - \widehat{\psi}(\{f,g\})
		  = L_{X_{f}}^*\widehat{\psi}(g),
	\]
	since $f$ and $\{f,g\}$ are in $\fg_{<n}$, and $\mathrm{ad}_{f} = L_{X_{f}}$ because $R(f) = 0$, cf.~\eqref{E:bra.func.2}.
	Since $\fg_{\leq -1}$ acts transitively, $\widehat{\psi}(g)$ is constant, by connectedness of $U$.
\end{proof}

\begin{Lemma}\label{Lemma:vanishHeis0}
	If $U$ is connected and $H^1(U;\mathbb R)=0$, then every 1-cocycle $\widehat{\psi} \colon \fg \rightarrow C^{\infty}_{c}(U)'$ is cohomologous to a 1-cocycle that vanishes on $\fg_{\leq0}$.
\end{Lemma}

\begin{proof}
	By Lemma~\ref{Lemma:vanishHeis} we may assume that $\widehat\psi$ vanishes on $\mathfrak g_{\leq-1}$.
	Then, according to Lemma~\ref{Lemma:ConstantValues}, the restriction of $\widehat{\psi}$ to $\fg_0$ takes values in $\R\chi$. 
	For $f\in \fg_0$, the cocycle condition with $\{t,f\} = 0$ yields 
	\[
	\mathrm{ad}^*_{t}\widehat{\psi}(f) - \mathrm{ad}^*_{f}\widehat{\psi}(t) =0,
	\]
	so $\mathrm{ad}^*_{f}\widehat{\psi}(t) = 2(n+2) \widehat{\psi}(f)$.
	With $\eta := \frac{1}{2(n+2)} \widehat{\psi}(t)$, we find that $\widehat{\psi}' := \widehat{\psi} - d\eta$
	is cohomologous to $\widehat{\psi}$, and $\widehat{\psi}'|_{\fg_{\leq 0}} = 0$.
\end{proof}

\begin{Lemma}\label{LocalVan}
	Let $U$ be connected.
	If $\widehat\psi\colon\mathfrak g\to C^\infty_{c}(U)'$ is a 1-cocycle that vanishes on $\mathfrak g_{\leq0}$, then $\widehat\psi=0$.
\end{Lemma}

\begin{proof}
	It suffices to show $\widehat\psi|_{\mathfrak g_k}=0$ for all $k\geq1$.
	Proceeding by induction on $k$, we assume $\widehat\psi|_{\mathfrak g_{<k}}=0$.
	Then, by Lemma~\ref{Lemma:ConstantValues}, the restriction of $\widehat\psi$ to $\mathfrak g_k$ takes values in $\R\chi$.
	We distinguish two cases.

	If $k\neq 2(n+2)$ then by the cocycle identity with $\widehat{\psi}(t) = 0$ and $f\in \fg_k$, we find 
	\[
		\ad^*_{t}\widehat{\psi}(f) = \widehat{\psi}(\{t,f\}),
	\]
	so $2(n+2) \widehat{\psi}(f) = k\widehat{\psi}(f)$, cf.~\eqref{E:chi.action}. 
	As $k\neq2(n+2)$, we conclude $\widehat{\psi}(f)=0$.
	Hence, $\widehat\psi|_{\mathfrak g_k}=0$.
 
	It remains to consider the case $k=2(n+2)$.
	Since $\widehat{\psi}(h) = 0$ for $h\in \fg_0$, the cocycle identity yields
	\[
		\widehat{\psi}(\{h, f\}) = \mathrm{ad}^*_h\widehat{\psi}(f)
	\]
	for all $f\in \fg_{2(n+2)}$ and $h\in \fg_0$. So $\widehat{\psi} \colon \fg_{2(n+2)} \rightarrow \R\chi$ is an intertwiner 
	of $\fg_0$-representations. Recall that $\fg_0=\mathbb{R}t\oplus\mathfrak{sp}(2n,\R)$.

	For $k = 2(n+2)$ it is automatically an intertwiner for the center $\R t \subseteq \fg_0$, 
	so the extra information we get is that it is an intertwiner from the (real) $\mathfrak{sp}(2n,\R)$-representation 
	$\fg_{2(n+2)}$ to the trivial $\mathrm{sp}(2n,\R)$-representation $\R\chi$. 
	
	Every $f\in \fg_{2(n+2)}$ can be written as $t^kp(x_1, \ldots, x_n; y_1, \ldots, y_n)$, where $p$ is a homogeneous 
	polynomial of degree $2j = {2(n-k + 3)}$ in the $x$ and $y$ variables only. For $h\in \mathfrak{sp}(2n,\R)$ we have $\mathrm{ad}_{h} = L_{X_h}$ 
	so $\mathrm{ad}_h(f_1f_2) = f_1\mathrm{ad}_h(f_2) + \mathrm{ad}_{h}(f_1)f_2$. As an $\mathfrak{sp}(2n,\R)$-representation, 
	we therefore have 
	\be\label{eq:sp2ndecomposition}
	\fg_{2(n+2)} = \bigoplus_{j=0}^{n+3} S^{2j}(\R^{2n}). 
	\ee
	For $j=0$, we always have the trivial subrepresentation $\R t^{n+3} \subseteq \fg_{2(n+2)}$.
	For $j>0$, the $\mathfrak{sp}(2n,\R)$-representation $S^{2j}(\R^{2n})$ 
	is irreducible, so the intertwiner $\widehat{\psi}$ into the trivial representation must be zero there (by Schur's Lemma). 
	
	It is left to show that the representation is trivial also on $\mathbb{R}t^{n+3}$. 
	Since $t^2 \in \fg_{2}$ and $t^{n+2} \in \fg_{2n+2}$, we have $\widehat{\psi}(t^2) = 0$ and $\widehat{\psi}(t^{n+2}) = 0$.
	By \eqref{eq:adtsquared} we have $\{t^2, t^{n+2}\} = 2nt^{n+3}$.  By the cocycle identity we have
	\[
	2n\widehat{\psi}(t^{n+3}) = \mathrm{ad}^*_{t^2}\widehat{\psi}(t^{n+2}) - \mathrm{ad}^*_{t^{n+2}} \widehat{\psi}(t^{2}) = 0,
	\]
	so $\widehat{\psi}$ vanishes on $\fg_{2(n+2)}$.

	This concludes the proof.
\end{proof}
	
Combining Lemmas~\ref{Lemma:vanishHeis0} and \ref{LocalVan} we obtain Lemma~\ref{L:LocalVan}, whence Proposition~\ref{thm_local}.

\section{From local to global cohomology}\label{S:localtoglobal}

Throughout this section $(M,\xi)$ denotes a contact manifold and $\ell=TM/\xi$ the corresponding line bundle.
Recall the canonical identifications $\mathfrak X(M,\xi)=\Gamma(\ell)$ and $\mathfrak X_c(M,\xi)=\Gamma_c(\ell)$.

We now turn to the first main result of this paper:

\begin{Theorem}\label{thm_global_compact}
	For every contact manifold $(M,\xi)$ the $LF$-Lie algebra $\mathfrak{X}_c(M,\xi)$ of compactly supported contact vector fields is centrally closed, i.e.,
	\[
		H^2\bigl(\mathfrak{X}_c(M,\xi),\mathbb{R}\bigr)=0.
	\]
\end{Theorem}

Let $\mathcal{U}=\{U_i\}_{i\in I}$ be an open cover of $M$, where each $U_i$ is contactomorphic to 
a contractible open subset of $\mathbb R^{2n+1}$ equipped with the contact structure provided by the form $\alpha$ in~\eqref{eq:skewsymmmetricnormalform}.
We will deduce the global result from the local result via a diagram chase involving the following commutative diagram: 
\[
	\begin{tikzcd}
		C^1(\Gamma_{c}(\ell),\mathbb{R}) \arrow[d,"d"]\arrow[r,"\check{\delta}"]& \prod_{i\in I} C^1(\Gamma_{c}(\ell_{U_i}),\mathbb{R}) \arrow[d,"d"]\arrow[r, "\check{\delta}"]
		& \prod_{i, j\in I} C^1(\Gamma_{c}(\ell_{U_i\cap U_j}),\mathbb{R})
		\arrow[d,"d"]
		\\
		Z^2(\Gamma_{c}(\ell),\mathbb{R})\arrow[r,"\check{\delta}"] &\prod_{i\in I} Z^2(\Gamma_c(\ell_{U_i}),\mathbb{R}) \arrow[r, "\check{\delta}"] 
		& \prod_{i, j\in I} Z^2(\Gamma_{c}(\ell_{U_i\cap U_j}),\mathbb{R})
	\end{tikzcd}
\]
Here $\check{\delta}$ denotes the \v{C}ech differential, given by $(\check{\delta}\omega)_i=\omega\vert_{U_i}$ for $\omega\in C^\bullet(\Gamma_c(\ell),\mathbb R)$
and $(\check{\delta}\beta)_{ij}=\beta_{j}|_{U_i\cap U_j}-\beta_{i}|_{U_i\cap U_j}$ for $\beta\in\prod_{i\in I}C^\bullet(\Gamma_c(\ell_{U_i}),\mathbb R)$. 

Notice beforehand:
\begin{enumerate}[(a)]
	\item	The upper row is exact, since $\Gamma_c(-)'$ is a fine sheaf \cite[Appendix~A]{JanssensNiestijl2025}.
	\item	The vertical map in the middle is onto by the local result in Proposition~\ref{thm_local}.
	\item	The vertical map on the right is injective by perfectness of $\Gamma_c(\ell)$, cf.\ Theorem~\ref{T:perfect}.
\end{enumerate}
We need one further observation: 

\begin{Lemma}\label{injectivity}
	The map $\check{\delta}\colon Z^2(\Gamma_c(\ell),\mathbb{R})\to\prod_{i\in I}Z^2(\Gamma_c(\ell_{U_i}),\mathbb{R})$ is injective.
\end{Lemma}

\begin{proof}
	Consider a continuous 2-cocycle $\psi\colon\Gamma_c(\ell)\times\Gamma_c(\ell)\to\mathbb R$.
	Then $\psi$ is diagonal according to Proposition~\ref{diagonal}, i.e., the corresponding distribution on $M\times M$ is supported along the diagonal.
	If $\psi|_{U_i}=0$, then the latter distribution vanishes on $U_i\times U_i$.
	Since $\bigcup_{i\in I}U_i\times U_i$ covers the entire diagonal in $M\times M$, every 2-cocylce $\psi$ for which $\check\delta\psi=0$ must vanish.
\end{proof}

\begin{proof}[Proof of Theorem~\ref{thm_global_compact}]
	Consider $\omega\in Z^2(\Gamma_c(\ell),\mathbb R)$.
	In view of (b) there exists $\beta\in\prod_{i\in I}C^1(\Gamma_c(\ell_{U_i}),\mathbb R)$ with $d\beta=\check\delta\omega$.
	By commutativity of the diagram,
	\[
		d(\check{\delta}\beta)=\check{\delta}(d\beta)=\check\delta\check\delta\omega=0.
	\]
	Using (c) we obtain $\check\delta\beta=0$.
	Hence, by (a), there exists $\alpha\in C^1(\Gamma_c(\ell),\mathbb R)$ such that $\check\delta\alpha=\beta$.
	Then
	\[
		\check\delta d\alpha=d\check\delta\alpha=d\beta=\check\delta\omega.
	\]
	Using Lemma~\ref{injectivity} we conclude $d\alpha=\omega$.
\end{proof}

In the remaining part of this section we prove our second main result:

\begin{Theorem}\label{thm_global}
	For every contact manifold $(M,\xi)$ the Fr\'echet Lie algebra $\mathfrak{X}(M,\xi)$ of contact vector fields is centrally closed, i.e.,
	\[
		H^2\bigl(\mathfrak{X}(M,\xi),\mathbb{R}\bigr)=0.
	\]
\end{Theorem}

We will reduce this to the compactly supported version using the chain map
\[
	\iota^*\colon C^q(\Gamma(\ell),\mathbb R)\to C^q(\Gamma_c(\ell),\mathbb R)
\]
induced by the (continuous) inclusion $\iota\colon\Gamma_c(\ell)\to\Gamma(\ell)$.
This chain map is injective because $\Gamma_c(\ell)$ is dense in $\Gamma(\ell)$.

In view of Theorem~\ref{thm_global_compact} it suffices to show:

\begin{Lemma}\label{inject}
	The induced map $\iota^*\colon H^2(\Gamma(\ell),\mathbb{R})\rightarrow H^2(\Gamma_c(\ell),\mathbb{R})$ is injective. 
\end{Lemma}

For the proof of this lemma we need some preparations.

\begin{Definition}\label{D:diag.supp}
	For a diagonal {$2$-cochain} $\psi\in C^2(\Gamma_c(\ell),\mathbb{R})$, its support $\supp(\psi)$ is defined as the set of points $x\in M$ 
	such that for any open neighborhood $U$ of $x$, there exist $f,g \in\Gamma_c(\ell_U)$ with $\psi(f,g)\neq0$.
\end{Definition}

By Proposition~\ref{diagonal} we know that every 2-cocycle on $\Gamma_c(\ell)$ is diagonal.

\begin{Lemma}\label{suport}
	Every 1-cochain $\beta\in\Gamma_c(\ell)'$ satisfies $\supp(\beta)\subseteq \supp(d\beta)$.
\end{Lemma}

\begin{proof}
	Take $x\not\in\supp(d\beta)$. 
	Then there exists an open neighborhood $U$ of $x$ such that $d\beta(\sigma,\tau)=0$ for all $\sigma,\tau\in\Gamma_c(\ell_U)$.
	Let $\rho\in\Gamma_c(\ell_U)$.
	By perfectness of $\Gamma_c(\ell_U)$, cf.~Theorem~\ref{T:perfect}, there exist $\sigma_i,\tau_i\in\Gamma_c(\ell_U)$ such that $\rho=\sum_{i=1}^k\{\sigma_i,\tau_i\}$.
	We obtain
	\[
		\beta(\rho)
		=\beta\Bigl(\sum_{i=1}^k\{\sigma_i,\tau_i\}\Bigr)
		=-\sum_{i=1}^kd\beta(\sigma_i,\tau_i)=0.
	\]
	Hence $x\not\in\supp(\beta)$, which shows that $\supp(\beta)\subseteq\supp(d\beta)$.  
\end{proof}

\begin{proof}[Proof of Lemma~\ref{inject}]
	Consider a $2$-cocycle $\psi\in Z^2(\Gamma(\ell),\mathbb{R})$ with $\iota^*[\psi]=0$.
	Hence, there exists $\beta\in C^1(\Gamma_c(\ell);\mathbb R)=\Gamma_c(\ell)'$ such that $\iota^*\psi=d\beta$.
	Recall that for the space $B(\Gamma(\ell),\Gamma(\ell))$ of all continuous bilinear maps $\Gamma(\ell)\times\Gamma(\ell)\to\mathbb R$ we have canonical identifications
	\[
		B(\Gamma(\ell),\Gamma(\ell))
		=\bigl(\Gamma(\ell)\hat\otimes\Gamma(\ell)\bigr)'
		=\Gamma(\ell\boxtimes\ell)'
		=\Gamma^{-\infty}_c\bigl((\ell\boxtimes\ell)^*\otimes|\Lambda|_{M\times M}\bigr),
	\]
	where the right hand side denotes the space of compactly supported distributional sections, cf.~\cite[Prop~43.8, Thm~51.6, and Thm~24.2]{Tre67}.
	In particular, $\iota^*\psi$ may be regarded as a compactly supported distribution on $M\times M$.
	Hence, the diagonal cycle $d\beta$ has compact support in the sense of Definition~\ref{D:diag.supp}.
	Using Lemma~\ref{suport} we see that $\beta$ has compact support.
	Hence, $\beta$ extends continuously to $\Gamma(\ell)$, i.e., there exists $\bar\beta\in\Gamma(\ell)'$ with $\iota^*\bar\beta=\beta$,
	again because of the canonical identification $\Gamma(\ell)'=\Gamma^{-\infty}_c(\ell^*\otimes|\Lambda|_M)$, see \cite[Thm~24.2]{Tre67}.
	We obtain $\iota^*\psi=\iota^*d\bar\beta$, that is, $\psi$ and $d\bar\beta$ coincide on $\Gamma_c(\ell)\times\Gamma_c(\ell)$.
	Since $\Gamma_c(\ell)$ is dense in $\Gamma(\ell)$, continuity of $\psi$ yields $\psi=d\bar\beta$. 
	Therefore, $[\psi]=0$ in $H^2(\Gamma(\ell),\mathbb{R})$, hence the injectivity.  
\end{proof}

This concludes the proof of Theorem~\ref{thm_global}.

\end{document}